\documentclass[11pt,letterpaper]{amsart}

\usepackage{tikz}
\usetikzlibrary{arrows.meta}
\usepackage{url}
\usepackage{graphicx}

\usepackage{amssymb}
\usepackage[T1]{fontenc}
\usepackage{mathscinet}
\usepackage{enumitem}

\allowdisplaybreaks%

{\theoremstyle{plain}%
 \newtheorem{theorem}{Theorem}
 
 \newtheorem{lemma}{Lemma}% 
}
{\theoremstyle{remark}
\newtheorem{remark}{Remark}
}
{\theoremstyle{definition}

\newtheorem{example}{Example}
}

\title[On a problem due to Erd\H os related to practical numbers]{On a problem due to Erd\H os related to practical numbers}
\author{John M.\ Campbell}
\address{Department of Mathematics and Statistics, Dalhousie University,
Halifax, NS B3H 4R2, Canada}
\email{jh241966@dal.ca}
 
\keywords{practical number, divisor, subset sum, additive base, Egyptian fraction}

\subjclass[2020]{Primary 11A25; Secondary 11B13}

\begin{document}

\begin{abstract}
 A positive integer $n$ is said to be \emph{practical} if each integer $m$ in $\{ 1, 2, \ldots, n \}$ can be written as a sum of pairwise distinct 
 positive divisors of $n$. For a practical number $n$, we write $f(n)$ in place of the least integer $k$ such that each element $m$ in $\{ 1, 
 2, \ldots, n \}$ can be written as a sum of at most $k$ distinct and positive divisors of $n$. The problem as to whether or not 
 $\frac{f(n)}{\log \log n} \to \infty$ (for practical numbers $n \to \infty$) was posed by Erd\H{o}s in 1983 [\emph{Congr.\ Numer.}] 
 and in 1998, via the Proceedings of the International Conference in Eger, Hungary. This problem seems to have remained open, and was 
 originally motivated by the study of Egyptian fractions. We succeed in solving this problem in the affirmative, and, moreover, we prove 
 the stronger result such that $$ f(n) \geq \frac{1}{128} \log \log n \, \log \log \log n $$ for all sufficiently large practical numbers $n$. 
 \end{abstract}

\maketitle

\section{Introduction}
 The purpose of this paper is to solve a problem that was twice given as an unsolved problem by Erd\H os \cite{Erdos1983,Erdos1998} and 
 that seems to have remained open. This problem, as formulated in an equivalent way below, concerns the concept of a \emph{practical 
 number}, as defined below,     and       does not seem to be included in the usual Erd\H os problems 
 site\footnote{See \url{https://www.erdosproblems.com/}}. We solve, in this paper, Erd\H{o}s's problem in the affirmative, by building on 
 our extensive interactions with GPT‑6 Astra Pro. 

 If $n > 0$ is an integer such that each integer in the interval $[1, n]$ is the sum of the elements of some subset of the positive divisors 
 of $n$, then $n$ is said to be \emph{practical}. 

\begin{example}
 We see that the integer 8 is a practical number, in view of the integer partitions illustrated with the equalities among $1 = 1$, $2 = 2$, 
 $3 = 2 + 1$, $4 = 4$, $5 = 4 + 1$, $6 = 4 +2$, $7 = 4 + 2 +1$, and $8 =8$. In contrast, the integer $n = 10$ is not a practical number, 
 since the set of positive divisors of 10 is $\{ 1, 2, 5, 10 \}$, and since the integer $4 \leq n$ cannot be expressed as a sum of distinct 
 elements in the given divisor set. 
\end{example}

 Following the work of Wu \cite{Wu2020}, we let $q_{n}$ denote the $n^{\text{th}}$ (smallest) practical number. This gives rise to the 
 integer sequence $(q_n : n \in \mathbb{N})$ indexed in the On-line Encyclopedia of Integer Sequences\footnote{See 
 \url{https://oeis.org/}.} as {\tt A005153}. The extent of the number-theoretic interest in the study of practical numbers 
 may be seen in relation to many notable references, over the decades, on practical numbers, 
 again with reference to the given OEIS entry. 

 For a positive integer $n$, let $D(n)$ denote the set of distinct positive divisors of $n$. Now, let $n$ be a practical number. Define
\begin{equation}\label{definefn}
 f(n) = \max_{m \in \{ 1, 2, \ldots, n \}} \min\left\{ |S| : S\subseteq D(n), \sum_{d \in S} d = m \right\}. 
\end{equation}
 The definition in \eqref{definefn} agrees with the definition of a function that Erd\H os \cite{Erdos1998} denoted as in \eqref{definefn} 
 and previously defined             in 1983 \cite{Erdos1983}. More precisely, Erd\H os defined $f(n)$, again for practical $n$, so that 
 $f(n)$ is the smallest integer for which each positive integer $m < n$ is the sum of at most $f(n)$ distinct positive divisors of $n$. It is 
 nearly immediate that this is equivalent, for practical $n \geq 2$, to the definition in \eqref{definefn}, as may be verified. 

\begin{example}
 The sixth practical number $q_6$ is equal to $12$, and we claim that $f(q_6) = 3$. The set of positive divisors of $12$ is $\{ 1, 2, 3, 4, 6, 
 12 \}$, and we proceed to form an integer partition for each $m \in \{ 1, 2, \ldots, 11 \}$ with distinct parts taken from the given divisor 
 set, as in the integer partitions corresponding to the equalities among $1 = 1$, $2 = 2$, $3=3$, $4=4$, $5 = 4 + 1$, $6 = 6$, $7 = 6 + 
 1$, $8 = 6 + 2$, $9 = 6 + 3$, $10 = 6 + 4$, and $11 = 6 + 4 + 1$. Each such partition has at most three distinct parts, so $f(12) \leq 
 3$. On the other hand, for a partition of $11$ with distinct parts from the given divisor set, the part $12$ could not appear, 
 and the sum of the two largest possible parts strictly less than $12$ is $10 < 11$, 
 so $11$ cannot be written using only one or two distinct divisors of $12$, so that $f(12) \geq 3$. 
\end{example}

 Erd\H os \cite{Erdos1983,Erdos1998} suggested that 
\begin{equation}\label{mainproblem} 
 \frac{f(n)}{\log \log n} \to \infty, 
\end{equation}
 for practical numbers $n \to \infty$, and left proving this as an open problem. We succeed in proving \eqref{mainproblem}, as in 
 Section \ref{secmain} below. Based on the extant references citing Erd\H os's published works involving the above problem, 
 it seems that this problem has not been solved in these citing references. 
 As of this work being completed, the integer sequence 
\begin{multline*} 
 \big( f(q_n) : n \in \mathbb{N} \big) 
 = \\ \big( 1, 1, 2, 2, 3, 3, 4, 3, 4, 3, 4, 4, 5, 4, 4, 4, 4, 4, 5, 4, 6, 5, 4, 6, 5, 4, 6, 4, 4, 6, \ldots \big) 
\end{multline*}
 is not included in the OEIS. 

\section{Background}
 A landmark result in the study of practical numbers is due to Weingartner \cite{Weingartner2015}, who proved, in an equivalent way, that 
 there exists a constant $c > 0$ such that 
\begin{equation}\label{qnsim} 
 q_n \sim \frac{n \log n}{c}. 
\end{equation}
 From \eqref{qnsim}, we find that Erd\H os's conjectured result 
 indicated in 
 \eqref{mainproblem} holds if and only if 
$ \lim_{n \to \infty} \frac{f(q_{n})}{\log \log n} = +\infty$. 

 An immediate implication of an earlier result due to Erd\H os \cite{Erdos1950} is such that 
\begin{equation}\label{crudelower}
 \log \log n - 1 < f(n) 
\end{equation} 
 holds for each practical integer $n \geq 2$. Yokota \cite{Yokota1992} also studied the arithmetic function on the right-hand side of 
 \eqref{crudelower} (and denoted it by $l(n)$), and obtained a lower bound
 for $f(n)$ involving the number of positive divisors of $n$. 

 The Erd\H os Problem $\#$18, as recorded in the current Erd\H os Problems site, concerns \emph{upper} bounds for expressions 
 equivalent to $ f(q_n)$, but we see that whether or not \eqref{mainproblem} holds depends on \emph{lower} 
 bounds for expressions of the form $ f(q_n)$. See also the Erd\H os Problem $\#$304, which concerns the minimum number $N(a, b)$ 
 of distinct unit fractions summing
 to $\frac{a}{b}$, which is related to the $f$-function defined above, 
 in the sense that: If $N(b) = \max_{1 \leq a < b} N(a, b)$, then 
\begin{equation}\label{relateNf}
 N(n) \leq f(n)
\end{equation}
 for practical $n\geq 2$. The Erd\H os Problem $\#$304 is given by the general problem of estimating $N(b)$ and concerns a purported 
 upper bound for $N(b)$, but we would require a \emph{lower} bound for $N(b)$ in order to apply 
 \eqref{relateNf} in relation to the problem indicated in \eqref{mainproblem}. 

 A recent preprint from OpenAI\footnote{See \url{https://github.com/openai/math/blob/main/lean/docs/025.md}.}
 provides a purported proof of the bound 
\begin{equation}\label{Nbupper} 
 N(b) \ll \log \log b 
\end{equation} 
 conjectured by Erd\H os, as in the above referenced
 Erd\H os Problem $\#$304. As suggested above, since $N(n) \leq f(n)$ for practical $n \geq 2$, 
 the purported upper bound in \eqref{Nbupper}
 does not imply any lower bound for $f(n)$ that would imply \eqref{mainproblem}. 

 The problem indicated in \eqref{mainproblem} was originally motivated by the study of Egyptian fractions \cite{Erdos1983}. Indeed, the 
 connection between $f(n)$ and Egyptian fractions may be seen as follows. 
 First, expressing an integer $m$ as a sum of distinct divisors of $n$ is equivalent, after division by $n$, 
 to expressing $\frac{m}{n}$ as a sum of distinct unit fractions such that each of the denominators of these unit fractions
 divides $n$. If $n \geq 2$ is a practical integer, we have that $f(n)$ is the least uniform bound 
 on the number of terms required for such Egyptian fraction expansions over $m \in \{ 1, 2, \ldots, n-1 \}$. 

\section{Main construction}\label{secmain} 
 We recall some standard notation for familiar number-theoretic functions, for the purposes of our construction. In this direction, we write 
 $p_i$ in place of the $i^{\text{th}}$ smallest prime. 
 For an integer $n$ exceeding $1$, 
we write $\Omega(n)$ in place of the total number of prime factors of $n$, counted with multiplicities, 
 and we adopt the convention whereby $\Omega(1) = 0$. 

 For an integer $n > 0$ and a real value $x \geq 1$, define
\begin{equation}\label{defineDnx}
 D_{n}(x) = \#\{ d : d \mid n, \, d \leq x \}. 
\end{equation}
 An equivalent version of the function in \eqref{defineDnx}
 is defined by de la Bret\`eche \cite{delaBreteche2001}, and Theorem 3 from de la Bret\`eche 
 implies that 
\begin{equation}\label{fromdelaBreteche}
 \log D_n(e^t) \leq \frac{t}{\log \log n}\left( 1 + \log \frac{\log n}{t} \right) 
 + o\left( \frac{\log n}{\log \log n} \right) 
\end{equation}
 uniformly for $0 < t \leq \frac{1}{2} \log n$, as $n \to \infty$. The error term in 
 \eqref{fromdelaBreteche} is not sufficient for our purposes, 
 but the result proved below provides the required uniform bound. 
 Our proof of this result uses a counting argument related
 to that employed in de la Bret\`eche's derivation of the cited result implying \eqref{fromdelaBreteche}. 

 Before stating and proving the lemma required below, 
 we state some elementary inequalities required for our purposes. 
 First, we require the well known inequality 
\begin{equation}\label{binomineq}
 \sum_{j=0}^{k} \binom{n}{j} \leq \left( \frac{en}{k} \right)^{k} 
\end{equation}
 for $k \in \{ 1, 2, \ldots, n \}$ 
 arising in applications related to high-dimensional probability \cite[p.\ 4]{Vershynin2018}. 
 Also, we require the inequality such that 
\begin{equation}\label{floorinequality}
 \frac{ \left\lfloor \frac{A}{B} \right\rfloor }{ \left\lfloor \frac{C}{B} \right\rfloor } 
 \leq \frac{2A}{C} 
\end{equation}
 for real numbers $A$, $B$, and $C$ such that $A \geq 0$ and $C \geq B > 0$, 
 and the relation in \eqref{floorinequality} can be verified in a nearly immediate way. 

\begin{lemma}\label{uniformlemma}
 For all sufficiently large positive integers $n$ (where $n$ is not necessarily practical), 
 the relation 
\begin{equation}\label{endfirstlem}
 \log D_{n}(e^{t}) \leq \frac{16 t}{\log \log n}\left( 1 + \log \frac{\log n}{t} \right) 
\end{equation}
 holds uniformly for $t$ such that 
\begin{equation}\label{lowerrootlog} 
 \sqrt{\log n} \leq t \leq \frac{\log n}{2}. 
\end{equation} 
\end{lemma}

\begin{proof}
 Let $n$ be a sufficiently large positive integer, and let $t$ be an arbitrary real number
 satisfying the relations displayed in \eqref{lowerrootlog}. 
 Write 
\begin{equation}\label{yintermst}
 y = \frac{t}{(\log t)^2}. 
\end{equation} 
 For all sufficiently large $t$, the definition in \eqref{yintermst} gives us that the relations among 
\begin{align}
 \log y & \geq \frac{1}{2} \log t \ \text{and} \label{logygeqhalf} \\ 
 \log\left( 1 + \frac{t}{\log 2} \right) & \leq 2 \log t \label{nestedlogleq}
\end{align}
 hold. Choose a fixed $t_0 \geq e$ such that these inequalities hold for each $t \geq t_0$.
 Since $t \geq \sqrt{\log n}$, 
 the inequalities in \eqref{logygeqhalf} and \eqref{nestedlogleq}
 hold for each $t$ in the interval indicated in \eqref{lowerrootlog} whenever 
\begin{equation}\label{expsquare} 
 n \geq e^{t_{0}^{2}}. 
\end{equation} 

 For a given divisor $d \geq 2$ of $n$ satisfying 
\begin{equation}\label{dleqet}
 d \leq e^{t}, 
\end{equation} 
 we highlight the unique factorization 
\begin{equation}\label{dequalsuv}
 d = uv 
\end{equation} 
 such that all prime factors of $u$ are at most $y$ and each prime factor of $v$ exceeds $y$. 
 For the $d = 1$ case, we take $u = v = 1$. 
 
 For a prime $p$, writing $a$ in place of its exponent in the prime factorization of $d$, 
 since $p^{a} \mid d$, we find that $2^{a} \leq p^{a} \leq d \leq e^{t}$, so that $a \leq \frac{t}{\log 2}$. 
 So, the exponent of each prime $p \leq y$ in $u$ has at most 
 $1 + \big\lfloor \frac{t}{\log 2} \big\rfloor \leq 1 + \frac{t}{\log 2}$
 possible values (including the case for exponents equal to $0$). 
 Here $n$ and $t$ are fixed, and $d$ ranges over all positive divisors of $n$
 such that $d \leq e^t$. 
 So, since
 there are at most $y$ primes not exceeding $y$, 
 the number of possible values of $u$ is at most 
 $\big( 1 + \frac{t}{\log 2} \big)^y$. 
 As a consequence, the logarithm of the number of possible values of $u$ is at most 
\begin{align}
\begin{split}
 y \log\left( 1 + \frac{t}{\log 2}\right) 
 & \leq 2 y \log t \\ 
 & = \frac{2t}{\log t}. 
\end{split}\label{logofpossible}
\end{align} 
 From \eqref{lowerrootlog} and \eqref{logofpossible} together, we find that 
\begin{equation}\label{mainpossiblev}
 \log\big( \text{$\#$ of possible values of $u$} \big) 
 \leq \frac{4t}{\log \log n}, 
\end{equation}
 again for $d \mid n$ ranging over all possible values $d \leq e^t$. 
 
 Now, for $v > 1$, write 
\begin{equation}\label{factorv}
 v = p_{i_{1}} p_{i_{2}} \cdots p_{i_{\Omega(v)}} 
\end{equation}
 for prime factors $p_{i_{1}}$, $p_{i_{2}}$, $\ldots$, $p_{i_{\Omega(v)}}$, allowing for the possibility of repetitions. By construction, each 
 prime factor on the right-hand side of \eqref{factorv} exceeds $y$, so that \eqref{factorv} gives us that 
\begin{equation}\label{vbiggeryOmega} 
 v > y^{\Omega(v)}. 
\end{equation}
 Moreover, since 
\begin{equation}\label{vleqdleqexp} 
 v \leq d \leq e^t, 
\end{equation} 
 recalling \eqref{dleqet} and \eqref{dequalsuv}, a combined application of \eqref{vbiggeryOmega} and \eqref{vleqdleqexp} gives us that 
 $ y^{\Omega(v)} < e^t$, i.e., so that $ \Omega(v) \log y < t$. 
 Recalling how we defined $y$ in terms of $t$, as in \eqref{yintermst}, 
 we have that $y > 1$ for sufficiently large $t$, 
 and we are thus permitted to divide by $\log y > 0$, writing 
\begin{equation}\label{Omegaty} 
 \Omega(v) < \frac{t}{\log y}. 
\end{equation}
 For $v = 1$, the relation in \eqref{Omegaty}
 also holds. By writing the prime factorization of $n$, counting multiplicities, as 
\begin{equation}\label{factorbigger}
 n = \underbrace{ p_{j_{1}} p_{j_{2}} \cdots p_{j_{\ell_{1}}} }_{\text{each prime factor $\leq y$}} 
 \ \underbrace{p_{k_{1}} p_{k_{2}} \cdots p_{k_{\ell_{2}}} }_{\text{each prime factor $ > y$}}, 
\end{equation}
 allowing for $\ell_1 = 0$ and for $\ell_2 = 0$ with the understanding that
 the products over the empty set equal $1$, we obtain, from 
 \eqref{factorbigger}, that 
\begin{align}
\begin{split}
 n & \geq p_{j_{1}} p_{j_{2}} \cdots p_{j_{\ell_{1}}} \, y^{\ell_2} \\ 
 & \geq y^{\ell_2}. 
\end{split}\label{reducetoyell2}
\end{align}
 From \eqref{reducetoyell2}, we see that the number of prime factors of $n$ exceeding $y$, counted with multiplicity, 
 is at most $\frac{\log n}{\log y}$. 

 Now, from \eqref{factorv}, \eqref{Omegaty}, and the above bound for the number of prime factors of $n$ exceeding $y$ (with 
 multiplicity), we find that each possible value for $v$ can be obtained by selecting at most $\big\lfloor \frac{t}{\log y} \big\rfloor$
 entries from the tuple $(p_{k_{1}}, p_{k_{2}}, \ldots, p_{k_{\ell_{2}}} )$, 
 which consists of at most 
 $\big\lfloor \frac{\log n}{\log y} \big\rfloor$ prime factors (counting multiplicities). 
 Suppose that $v$ may be obtained by selecting exactly $j$ entries from the same tuple, 
 where $j \in \{ 0, 1, \ldots, \ell_{2} \}$, letting it be understood that the $j = 0$ case corresponds to the trivial
 case whereby $v = 1$. Since $v$ can be obtained by selecting at most $\big\lfloor \frac{t}{\log y} \big\rfloor$ 
 entries from the specified tuple, 
 we find that $j \in \big\{ 0, 1, \ldots, \min\big\{ \ell_{2}, \big\lfloor \frac{t}{\log y} \big\rfloor \big\} \big\}$. 
 By considering the combinations obtained by selecting entries with distinct positions in the tuple, 
 we find that 
\begin{align}
\begin{split}
 \text{$\#$ of possible values of $v$} 
 & \leq \sum_{j=0}^{\min\left\{ \ell_{2}, \left\lfloor \frac{t}{\log y} \right\rfloor \right\}}
 \binom{\ell_{2}}{j} \\ 
 & \leq \sum_{j=0}^{\left\lfloor \frac{t}{\log y} \right\rfloor} \binom{ \left\lfloor \frac{\log n}{\log y} \right\rfloor }{j}. 
\end{split}\label{splitpossiblev}
\end{align}
 To clarify, the number of possible values of $v$ 
 referenced in \eqref{splitpossiblev} and elsewhere 
 refers to the number of distinct values of $v$ for $v$ as in 
 \eqref{dequalsuv} as $d$ ranges over all positive divisors of $n$
 satisfying $d \leq e^{t}$. 

 Since $1 \leq \big\lfloor \frac{t}{\log y} \big\rfloor \leq \big\lfloor \frac{\log n}{\log y} \big\rfloor$ for all sufficiently large $n$, we see 
 that the relations among \eqref{splitpossiblev} and the 
 binomial sum inequality indicated in \eqref{binomineq} together give us that 
\begin{equation}\label{nonsumbound}
 \text{$\#$ of possible values of $v$}
 \leq \left( \frac{e \, \left\lfloor \frac{\log n}{\log y} \right\rfloor }{ 
 \left\lfloor \frac{t}{\log y} \right\rfloor } \right)^{\left\lfloor \frac{t}{\log y} \right\rfloor}. 
\end{equation}
 Recalling the definition in \eqref{yintermst}, we find that $t \geq \log y > 0$ for sufficiently large $t$, recalling the bounds on $t$ in 
 \eqref{lowerrootlog}. Similarly, the upper bound in \eqref{lowerrootlog}
 gives us that 
 $\frac{2 e \log n}{t} > 1$ holds. 
 So, the bound in 
 \eqref{nonsumbound} and the property of the floor function
 highlighted in \eqref{floorinequality} together give us that 
\begin{align*}
 \text{$\#$ of possible values of $v$} 
 & \leq \left( \frac{2 e \log n}{t} \right)^{ \left\lfloor \frac{t}{\log y} \right\rfloor } \\ 
 & \leq \left( \frac{2 e \log n}{t} \right)^{\frac{t}{\log y}} \\ 
 & = \exp\left( \frac{t}{\log y}\left( 1 + \log \frac{2 \log n}{t} \right) \right). 
\end{align*}
 Since each divisor $d \leq e^{t}$ of $n$ is uniquely determined by a pair $(u, v)$ of the form indicated in \eqref{dequalsuv}, an 
 application of the bound in \eqref{mainpossiblev}
 and the final bound above for the number of possible values of $v$ gives us that 
\begin{equation}\label{miscelementary}
 \log D_{n}(e^{t}) \leq \frac{4t}{\log \log n} + \frac{t}{\log y}\left( 1 + \log \frac{2 \log n}{t} \right). 
\end{equation}
 Since $\log y \geq \frac{1}{2} \log t \geq \frac{1}{4} \log \log n$, 
 where this first relation is from \eqref{logygeqhalf}, the relation in \eqref{miscelementary}
 gives us that 
\begin{equation}\label{combineineq1} 
 \log D_{n}(e^{t}) \leq \frac{4t}{\log \log n} \left( 2 + \log 2 + \log \frac{\log n}{t} \right). 
\end{equation}
 Finally, since $t \leq \frac{1}{2} \log n$, we have that 
\begin{equation}\label{combineineq2} 
 2 + \log 2 + \log \frac{\log n}{t} \leq 2 \left( 1 + \log \frac{\log n}{t} \right), 
\end{equation}
 so that an application of \eqref{combineineq1} and \eqref{combineineq2}
 gives us the desired result concerning \eqref{endfirstlem}. 

 Since $t_0$ is fixed, the condition in \eqref{expsquare}
 guarantees that the foregoing argument applies
 to every real value $t$ satisfying the relations in \eqref{lowerrootlog}. 
 This establishes the required uniformity in $t$. 
\end{proof}

\begin{remark}\label{remthreshold}
 It can be shown that Lemma \ref{uniformlemma} holds for every integer $n \geq 55$, but this explicit threshold is not directly needed for 
 our purposes. In a similar spirit, for $y$ as in \eqref{yintermst}, 
 the relation in \eqref{logygeqhalf} can be shown to hold for 
 all real $t \geq 5504$, and the relation in \eqref{nestedlogleq}
 can be shown to hold for all real $t \geq 2$. 
\end{remark}

 Our proof of Lemma \ref{lemsumlogD} requires a well-known
 basic counting argument referred to as the \emph{generalized pigeonhole principle}, 
 and it is useful for our purposes to state this explicitly: 
 If $N$ objects are distributed among $B$ containers, where $N$ and $B$ are positive integers, 
 then at least one container contains at least $\big\lceil \frac{N}{B} \big\rceil$ objects. 

 As in our proof of Lemma \ref{uniformlemma}, we require an elementary inequality involving binomial coefficients. Namely, 
 for integers $n \geq 1$ and $k \in \{ 0, 1, \ldots, n \}$, we 
 require the relation 
\begin{equation}\label{basicbinomial}
 \binom{n}{k} \leq n^k, 
\end{equation}
 which is immediate from the relations in 
 $\binom{n}{k} = \frac{ n (n-1) \cdots (n-k+1) }{k!} \leq \frac{n^k}{k!}$.

\begin{lemma}\label{lemsumlogD}
 Let $n$ be an integer exceeding $1$, and let $k$ be a positive integer. 
 Suppose that each integer $m \in \{ 1, 2, \ldots, n \}$ can be expressed as a sum of at most $k$ distinct positive divisors of $n$. Letting 
 $J$ denote a positive integer, we then let $t_J$, $t_{J-1}$, $\ldots$, $t_1$
 denote real values such that 
\begin{equation}\label{torder} 
 0 < t_{J} < t_{J-1} < \cdots < t_1 \leq \log n. 
\end{equation}
 Then there exist nonnegative integers $\rho_1$, $\rho_2$, $\ldots$, $\rho_{J}$
 such that $\sum_{i=1}^{J} \rho_{i} \leq k$ and such that: For each $j \in \{ 1, 2, \ldots, J \}$, the relation
 $$ \sum_{i=j}^{J} \rho_{i} \log D_{n}(e^{t_i}) \geq t_j - (J + 1) \log(k+1) $$ holds. 
\end{lemma}

\begin{proof}
 From the initial hypothesis, for an integer $m \in \{ 1, 2, \ldots, n \}$, there necessarily exists a subset $F_{m} \subseteq D(n)$ 
 satisfying both $|F_{m}| \leq k$ and 
\begin{equation}\label{mpartitiond} 
 m = \sum_{d \in F_{m}} d. 
\end{equation}
 For each member $m$ in $\{ 1, 2, \ldots, n \}$, fix one such set $F_{m}$, and define 
\begin{equation}\label{defineAm} 
 A_{m} = \left\{ \frac{n}{d} : d \in F_{m} \right\} \subseteq D(n). 
\end{equation}
 From the definition in \eqref{defineAm}, we find that 
\begin{align}
\begin{split}
 |A_{m}| & = |F_{m}| \\
 & \leq k. 
\end{split}\label{cardFmleqk} 
\end{align} 
 From \eqref{mpartitiond} and \eqref{defineAm} together, we find that 
\begin{equation}\label{sumfullAm} 
 \frac{m}{n} = \sum_{a \in A_{m}} \frac{1}{a}. 
\end{equation}

 Now, define 
\begin{equation}\label{definerim}
 r_{i}(m) := \begin{cases} 
 \#\{ a\in A_m : e^{t_{i+1}} < a \leq e^{t_{i}} \}, & \text{if $i \in \{ 1, 2, \ldots, J - 1 \}$;} \\ 
 \#\{ a \in A_m : a \leq e^{t_{J}} \}, & \text{if $i = J$.} 
 \end{cases} 
\end{equation}
 Observe that each expression of the form $r_i(m)$ is an integer (as each such expression is the cardinality of a finite set). Recalling the 
 order in \eqref{torder},  we find that the intervals among   $[1, e^{t_J}]$, $( e^{t_{J}}, e^{t_{J-1}} ]$, $\ldots$, 
 $(e^{t_{2}}, e^{t_{1}}]$ are pairwise disjoint 
 with union $[1, e^{t_1}]$. So, each element of $A_m$ not exceeding 
 $e^{t_1}$ is counted precisely once, and each larger element is counted zero times. We then see that 
\begin{align}
\begin{split}
 \sum_{i=1}^{J} r_i(m)
 & = \#\{ a \in A_m : a \leq e^{t_1} \} \\ 
 & \leq |A_m|, 
\end{split}\label{leqAm}
\end{align}
 so that \eqref{leqAm} and \eqref{cardFmleqk} 
 together give us that 
\begin{align}
\begin{split}
 \sum_{i=1}^{J} r_i(m)
 & \leq k. 
\end{split}\label{sumleqk}
\end{align}
 Since each expression of the form $r_{i}(m)$, for $i \in \{ 1, 2, \ldots, J \}$, is a nonnegative integer not exceeding $k$, 
 the tuple $\big( r_1(m), r_2(m), \ldots, r_{J}(m) \big)$
 takes at most $(k+1)^{J}$ distinct values as $m$ ranges over the values in $\{ 1, 2, \ldots, n \}$. 

 For 
\begin{equation}\label{aaainset}
 a_{1}, a_{2}, \ldots, a_{J} \in \{ 0, 1, \ldots, k \}, 
\end{equation} 
 define 
\begin{align}
\begin{split}
 & \mathcal{M}_{a_{1}, a_{2}, \ldots, a_{J}}
 = \\ 
 & \hspace{0.4in} \big\{ \ell \in \{ 1, 2, \ldots, n \} : r_{i}(\ell) = a_i 
 \ \text{for every} \ i \in \{ 1, 2, \ldots, J \} \big\}. 
\end{split}\label{definecalM}
\end{align}

 Let $(a_{1}, a_{2}, \ldots, a_{J})$ and $(b_1, b_2, \ldots, b_{J})$ be unequal tuples, for $a_{1}$, $ a_{2}$, $ \ldots$, $ a_{J} $ $ \in $ $ \{ 0$, 
 $ 1$, $ \ldots$, $ k \}$ 
 and for $b_{1}, b_{2}, \ldots, b_{J} \in \{ 0, 1, \ldots, k \}$. 
 Suppose that an integer $m \in \{ 1, 2, \ldots, n \}$ were to belong to 
 both $\mathcal{M}_{a_{1}, a_{2}, \ldots, a_{J}}$ and $\mathcal{M}_{b_{1}, b_{2}, \ldots, b_{J}}$.
 Then $r_{i}(m) = a_i$ for each $i \in \{ 1, 2, \ldots, J \}$ and 
 $r_{i}(m) = b_{i}$ for each $i \in \{ 1, 2, \ldots, J \}$, 
 contradicting that $(a_{1}, a_{2}, \ldots, a_{J})$ and $(b_1, b_2, \ldots, b_{J})$ 
 are unequal. 

 Fix an integer $m$ in $\{ 1, 2, \ldots, n \}$. From the definition on display in \eqref{definerim}, 
 we find that each expression of the form $r_{i}(m)$ is the cardinality of a subset of $A_{m}$. 
 This and \eqref{cardFmleqk} together give us that 
 each expression of the form $r_{i}(m)$ is in $\{ 0, 1, \ldots, k \}$
 So, from \eqref{aaainset}, 
 we are permitted to let $a_i = r_i(m)$
 for each index $i \in \{ 1, 2, \ldots, J \}$.
 With this understanding, we proceed to claim that 
\begin{equation}\label{mincalM} 
 m \in \mathcal{M}_{r_1(m), r_2(m), \ldots, r_J(m)} 
\end{equation}
 for each integer $m \in \{ 1, 2, \ldots, n \}$. 
 Indeed, from the definition on display in \eqref{definecalM}, we find that 
\begin{align}
\begin{split}
 & \mathcal{M}_{r_{1}(m), r_{2}(m), \ldots, r_{J}(m)}
 = \\ 
 & \hspace{0.4in} \big\{ \ell \in \{ 1, 2, \ldots, n \} : r_{i}(\ell) = r_i(m) 
 \ \text{for every} \ i \in \{ 1, 2, \ldots, J \} \big\}, 
\end{split}\label{specialcalM}
\end{align}
 and from \eqref{specialcalM}, it is immediate (after choosing $\ell = m \in \{ 1, 2, \ldots, n \}$) that 
 \eqref{mincalM} holds for all $m \in \{ 1, 2, \ldots, n \}$. 

 So, since each integer $m \in \{ 1, 2, \ldots, n \}$ belongs to at most one set of the form 
 $\mathcal{M}_{a_{1}, a_{2}, \ldots, a_{J}} \subseteq \{ 1, 2, \ldots, n \}$ 
 for $a_{1}, a_{2}, \ldots, a_{J} \in \{ 0, 1, \ldots, k \}$, 
 and, moreover, belongs to at \emph{least} one set of the form 
 $\mathcal{M}_{a_{1}, a_{2}, \ldots, a_{J}} \subseteq \{ 1, 2, \ldots, n \}$
 for $a_{1}, a_{2}, \ldots, a_{J} \in \{ 0, 1, \ldots, k \}$, 
 we find that the set of nonempty sets of the form 
 $\mathcal{M}_{a_{1}, a_{2}, \ldots, a_{J}} \subseteq \{ 1, 2, \ldots, n \}$
 for $a_{1}, a_{2}, \ldots, a_{J} \in \{ 0, 1, \ldots, k \}$
 is a partition of $\{ 1, 2, \ldots, n \}$ 
 into at most $(k+1)^{J}$ sets. 

 Now, recalling the notation given above and associated with the generalized pigeonhole principle, let $B$ denote the number of
 sets in 
 the set partition formed above, 
 so that $1 \leq B \leq (k + 1)^{J}$. 
 By the generalized pigeonhole principle 
 (with $N = n$), 
 there exists at least one tuple 
\begin{equation}\label{introducesss}
 (s_1, s_2, \ldots, s_J) \in \{ 0, 1, \ldots, k \}^{J} 
\end{equation} 
 such that 
\begin{align}
 |\mathcal{M}_{s_1, s_2, \ldots, s_J}|
 & \geq \left\lceil \frac{n}{B} \right\rceil \label{calMsss} \\ 
 & \geq \frac{n}{B} \nonumber \\
 & \geq \frac{n}{(k+1)^{J}}, \label{lowerforcalM} 
\end{align}
 and we proceed to let it be understood that the tuple in 
 \eqref{introducesss} (satisfying the above) is fixed. 
 Observe that $\mathcal{M}_{s_1, s_2, \ldots, s_J}$ is nonempty by construction, 
 i.e., since it is a member of a family of nonempty sets forming a partition of $\{ 1, 2, \ldots, n \}$. 
 So, we proceed to choose an integer $\mu$ in the nonempty set 
 $\mathcal{M}_{s_1, s_2, \ldots, s_J}$. So, from the definition in 
 \eqref{definecalM}, we see that $s_i = r_i(\mu)$ for all $i \in \{ 1, 2, \ldots, J \}$.
 This and \eqref{sumleqk} together give us that 
\begin{align}
\begin{split}
 \sum_{i=1}^{J} s_{i} 
 & = \sum_{i=1}^{J} r_{i}(\mu) \\ 
 & \leq k.
\end{split}\label{uppersums}
\end{align}

 Now, we fix an integer 
\begin{equation}\label{fixj}
 j \in \{ 1, 2, \ldots, J \}. 
\end{equation} 
 For each integer $\nu \in \mathcal{M}_{s_{1}, s_{2}, \ldots, s_{J}}$, define 
\begin{equation}\label{defineSjnu} 
 S_{j}(\nu) := \sum_{\substack{a \in A_{\nu} \\ a \leq e^{t_{j}}}} \frac{1}{a}. 
\end{equation}
 From the identity shown in \eqref{sumfullAm} and the definition presented in 
 \eqref{defineSjnu}, it is immediate that 
\begin{equation}\label{minusSj}
 \frac{\nu}{n} - S_{j}(\nu) = \sum_{\substack{a \in A_{\nu} \\ a > e^{t_{j}}}} \frac{1}{a} 
\end{equation}
 for a given integer $\nu$ in $\mathcal{M}_{s_1, s_2, \ldots, s_{J}}$. 
 So, through a combined application of \eqref{cardFmleqk}
 and \eqref{minusSj}, we see that 
\begin{align*}
 0 & \leq \frac{\nu}{n} - S_{j}(\nu) \\ 
 & \leq |A_{\nu}| e^{-t_{j}} \\ 
 & \leq k e^{-t_{j}}, 
\end{align*}
 again for a member $\nu$ of $\mathcal{M}_{s_{1}, s_{2}, \ldots, s_{J}}$. 
 We fix a real number $z$, and consider the integers $\nu \in \mathcal{M}_{s_1, s_2, \ldots, s_{J}}$
 satisfying $S_j(\nu) = z$. 
 For such integers $\nu$, the preceding inequalities give us that 
\begin{equation}\label{replacewithz} 
 0 \leq \frac{\nu}{n} - z \leq k e^{-t_{j}}, 
\end{equation}
 and we rewrite 
 \eqref{replacewithz} so that 
\begin{equation}\label{introducenz} 
 nz \leq \nu \leq n z + k n e^{-t_{j}}. 
\end{equation}
 So, from \eqref{introducenz}, we find that: 
 For each real number $z$, the integers $\nu \in \mathcal{M}_{s_{1}, s_{2}, \ldots, s_{J}}$
 such that $S_{j}(\nu) = z$ are in the interval
 $[nz, nz + k n e^{-t_{j}}]$. 
 So, there are at most $\lfloor k n e^{-t_{j}} \rfloor + 1$ 
 such integers. Also observe that: 
 From the inequalities in \eqref{torder}, 
 it is the case that $t_j \leq \log n$, which, in turn, implies that 
 $n e^{-t_{j}} \geq 1$. 
 So, the number of integers $\nu \in \mathcal{M}_{s_{1}, s_{2}, \ldots, s_{J}}$
 such that $S_{j}(\nu) = z$
 is at most 
\begin{equation}\label{boundSjnuz} 
 k n e^{-t_{j}} + 1 \leq (k + 1) n e^{-t_{j}}. 
\end{equation}

 Recall that $s_{1}$, $s_{2}$, $\ldots$, $s_{J}$ are as in \eqref{introducesss} and are fixed, according to our application of the generalized 
 pigeonhole principle 
 to obtain a lower bound for the size of 
 $\mathcal{M}_{s_{1}, s_{2}, \ldots, s_{J}}$. 
 Also recall that $j$ is a fixed element of the set indicated in \eqref{fixj}. 
 For $\nu \in \mathcal{M}_{s_1, s_2, \ldots, s_{J}}$, 
 and for an integer $i$ in $\{ j, j+1, \ldots, J \}$, 
 by letting $m = \nu$ in \eqref{definerim}, 
 the set indicated in the right-hand side of the definition in \eqref{definerim} 
 (again for $m = \nu$) such that $r_{i}(\nu)$ is equal to the cardinality of this set
 has $s_i = r_i(\nu)$ elements, according to the definition in \eqref{definecalM}. 

 Now, again with reference to the definition in \eqref{definerim}, we see that $s_i$ is either equal to the cardinality of 
\begin{equation}\label{possibleset1}
 \{ a \in A_\nu : e^{t_{i+1}} < a \leq e^{t_{i}} \}
\end{equation}
 or the cardinality of 
\begin{equation}\label{possibleset2}
 \{ a \in A_\nu : a \leq e^{t_{J}} \}, 
\end{equation}
 also recalling the definition in \eqref{defineAm}. So, the expression $s_i$ is the size of a set of positive divisors of $n$ (again with 
 reference to \eqref{defineAm}) not exceeding $e^{t_i}$. Consequently, each of the sets among \eqref{possibleset1} and 
 \eqref{possibleset2} takes at most 
 $$ \binom{ D_{n}(e^{t_i}) }{s_i} \leq D_n(e^{t_i})^{s_i} $$ 
 distinct values, where we have made use of \eqref{basicbinomial}, 
 and where $i \in \{ j, j+1, \ldots, J-1 \}$ in the first case
 and $i = J$ in the latter case. Now, observe that sets of the form 
 indicated in \eqref{possibleset1} for $i \in \{ j, j+1, \ldots, J-1 \}$
 along with the set in \eqref{possibleset2} are pairwise disjoint, 
 and that the union of the specified sets is 
 $\{ a \in A_{\nu} : a \leq e^{t_j} \}$. Observe that $S_{j}(\nu)$, as defined in 
 \eqref{defineSjnu}, is equal to the sum of the reciprocals of the elements in this union. 

 For each $\nu \in \mathcal{M}_{s_{1}, s_{2}, \ldots, s_{J}}$ and each integer $i \in \{ j, j+1, \ldots, J \}$, write 
\begin{equation*}
 C_{i}(\nu) := \begin{cases} 
 \{ a\in A_\nu : e^{t_{i+1}} < a \leq e^{t_{i}} \}, & \text{if $i \in \{ j, j+1, \ldots, J - 1 \}$;} \\ 
 \{ a \in A_\nu : a \leq e^{t_{J}} \}, & \text{if $i = J$.} 
 \end{cases} 
\end{equation*}
 Now, define
\begin{equation}\label{definecalT} 
 \mathcal{T} = \big\{ (C_j(\nu), C_{j+1}(\nu), \ldots, C_J(\nu) ) : \nu \in \mathcal{M}_{s_1, s_2, \ldots, s_{J}} \big\}. 
\end{equation}
 Since, for fixed $i \in \{ j, j+1, \ldots, J \}$, the set $C_{i}(\nu)$ takes at most $\binom{D_n(e^{t_i})}{s_i}$
 distinct values for $\nu \in \mathcal{M}_{s_1, s_2, \ldots, s_{J}}$, 
 the number of tuples in the right-hand side of \eqref{definecalT} is such that 
\begin{align}
\begin{split}
 |\mathcal{T}|
 & \leq \prod_{i=j}^{J} \binom{D_{n}(e^{t_{i}})}{s_i} \\ 
 & \leq \prod_{i=j}^{J} D_{n}(e^{t_{i}})^{s_{i}}. 
\end{split}\label{splitprodT}
\end{align}	

 From \eqref{defineSjnu}, we find that 
\begin{equation}\label{Sjdoublesum} 
 S_j(\nu) = \sum_{i=j}^{J} \sum_{a \in C_{i}(\nu)} \frac{1}{a} 
\end{equation}
 for each $\nu \in \mathcal{M}_{s_1, s_2, \ldots, s_{J}}$, and that any two integers in $\mathcal{M}_{s_1, s_2, \ldots, s_{J}}$
 that give rise to the same tuple in $\mathcal{T}$ produce the same value
 when inputted into $S_j$. This gives us the relation such that 
\begin{equation}\label{beforeR} 
 \#\{ S_j(\nu) : \nu \in \mathcal{M}_{s_1, s_2, \ldots, s_{J}} \} \leq |\mathcal{T}|. 
\end{equation}

 Recalling that $j$ is still fixed as in \eqref{fixj}, and recalling that $s_1$, $s_2$, $\ldots$, $s_{J}$ are still fixed as in \eqref{introducesss}, 
 we proceed to define 
\begin{equation}\label{Requalssize}
 R = \#\{ S_{j}(\nu) : \nu \in \mathcal{M}_{s_1, s_2, \ldots, s_{J}} \}, 
\end{equation}
 recalling that expressions of the form $S_{j}(\nu)$ are rational values according to \eqref{Sjdoublesum}. 
 Also, let $z_1, z_2, \ldots, z_{R} \in \mathbb{Q}$ denote 
 the distinct values taken by $S_j(\nu)$
 for $\nu \in \mathcal{M}_{s_{1}, s_{2}, \ldots, s_{J}}$. 
 
 Now, for $\ell \in \{ 1, 2, \ldots, R \}$, consider the set 
\begin{equation}\label{disjointforell} 
 \{ \nu \in \mathcal{M}_{s_{1}, s_{2}, \ldots, s_{J}} : S_{j}(\nu) = z_{\ell} \}. 
\end{equation}
 For distinct $\ell_1, \ell_2 \in \{ 1, 2, \ldots, R \}$, 
 if an integer $\nu \in \mathcal{M}_{s_{1}, s_{2}, \ldots, s_{J}}$
 were to belong to both 
 $$ \{ \nu \in \mathcal{M}_{s_{1}, s_{2}, \ldots, s_{J}} : S_{j}(\nu) = z_{\ell_1} \} $$
 and $$ \{ \nu \in \mathcal{M}_{s_{1}, s_{2}, \ldots, s_{J}} : S_{j}(\nu) = z_{\ell_2} \}, $$
 this would give us that $z_{\ell_{1}} = S_{j}(\nu) = z_{\ell_2}$, 
 contradicting that $z_{\ell_1}$ and $z_{\ell_2}$ are distinct. 
 Since every integer 
 $\nu \in \mathcal{M}_{s_{1}, s_{2}, \ldots, s_{J}}$ satisfies $S_{j}(\nu) = z_{\ell}$
 for some $\ell \in \{ 1, 2, \ldots, R \}$, we find that 
\begin{equation}\label{disjointunion} 
 \bigcup_{\ell=1}^{R} \big\{ \nu \in \mathcal{M}_{s_1, s_2, \ldots, s_{J}} 
 : S_j(\nu) = z_{\ell} \big\} = \mathcal{M}_{s_1, s_2, \ldots, s_{J}}, 
\end{equation}
 recalling that the sets indexed by $\ell \in \{ 1, 2, \ldots, R \}$ in \eqref{disjointunion} are pairwise disjoint. Since each of the $R$ pairwise 
 disjoint sets
 indicated in \eqref{disjointunion} contains at most $(k+1) n e^{-t_j}$ integers 
 (recalling \eqref{boundSjnuz}), we find that 
\begin{align}
\begin{split}
 |\mathcal{M}_{s_1, s_2, \ldots, s_J}|
 & = \sum_{\ell = 1}^{R} \#\{ \nu \in \mathcal{M}_{s_{1}, s_{2}, \ldots, s_{J}} : S_{j}(\nu) = z_{\ell} \} \\ 
 & \leq R (k+1) n e^{-t_{j}}.
\end{split}\label{splitsizecalM}
\end{align}
 From \eqref{beforeR} and \eqref{Requalssize} together, we find that 
 $R \leq |\mathcal{T}|$. 
 From this and \eqref{splitprodT} and \eqref{splitsizecalM}, we find that 
\begin{align}
\begin{split}
 |\mathcal{M}_{s_{1}, s_{2}, \ldots, s_{J}}|
 & \leq (k+1) n e^{-t_{j}} |\mathcal{T}| \\ 
 & \leq (k+1) n e^{-t_{j}} \prod_{i = j}^{J} D_{n}(e^{t_{i}})^{s_{i}}. 
\end{split}\label{calMboundprod}
\end{align}
 From the bounds among \eqref{lowerforcalM} and \eqref{calMboundprod}, we write 
\begin{equation}\label{rewritewithsum} 
 \frac{n}{(k+1)^{J}} \leq (k+1) n e^{-t_{j}} \prod_{i=j}^{J} D_{n}(e^{t_{i}})^{s_{i}}. 
\end{equation}
 As a direct consequence of \eqref{rewritewithsum}, we find that 
\begin{equation}\label{sumfromprod} 
 \sum_{i=j}^{J} s_{i} \log D_{n}(e^{t_{i}}) \geq t_{j} - (J+1) \log(k+1). 
\end{equation}
 Since $j \in \{ 1, 2, \ldots, J \}$ was arbitrary (recalling \eqref{fixj}), and since the nonnegative integers among $s_1$, $s_2$, $\ldots$, 
 $s_{J}$ were fixed before $j$ was chosen (recalling \eqref{introducesss}), we find that the relation in \eqref{sumfromprod} holds for 
 arbitrary $j \in \{ 1, 2, \ldots, J \}$. 
 The upper bound for $\sum_{i=1}^{J} s_{i}$ in \eqref{uppersums}
 then allows us to complete the proof, by taking $\rho_i = s_i$ for every element $i \in \{ 1, 2, \ldots, J \}$. 
\end{proof}

 We are now in a position to prove our main result and solve Erd\H os's problem in the affirmative. 

\begin{theorem}
 There exists an absolute integer $n_0$ such that each practical number $n \geq n_0$ is such that 
\begin{equation}\label{logloglog} 
 f(n) \geq \frac{1}{128} \log \log n \log \log \log n. 
\end{equation}
\end{theorem}

\begin{proof}
 Let $n \geq 55$ be a practical integer (recalling the thresholds indicated in Remark \ref{remthreshold}). If $f(n) \geq (\log 
 \log n)^{2}$, then the desired lower
 bound in \eqref{logloglog}
 would hold by virtue of the relation $\log \log \log n < \log \log n$.
 So, we henceforth assume that $f(n) < (\log \log n)^2$. 

 Now, let $k = f(n)$, let 
\begin{equation}\label{Jfloorlog} 
 J = \left\lfloor \frac{\log \log n}{2 \log 2} \right\rfloor, 
\end{equation} 
 and, for each integer $i \in \{ 1, 2, \ldots, J \}$, 
 let $t_i = \frac{\log n}{2^{i}}$. 
 Since $n \geq 55 > e^{4}$, we have that $J \geq 1$, 
 and the definition in \eqref{Jfloorlog}
 gives us that $2^{J} \leq \sqrt{\log n}$. In turn, this gives rise to the relations among 
\begin{equation}\label{chainuniform} 
 \sqrt{\log n} \leq t_{J} < t_{J - 1} < \cdots < t_1 = \frac{\log n}{2}. 
\end{equation}
 From \eqref{chainuniform}, an application of Lemma \ref{uniformlemma} 
 gives us that 
\begin{equation}\label{Dnexpti} 
 \log D_n(e^{t_i}) \leq \frac{16 t_i}{\log \log n}(1 + i \log 2) 
\end{equation}
 for each $i \in \{ 1, 2, \ldots, J \}$. 
 Recalling that $k = f(n)$, Lemma \ref{lemsumlogD} guarantees the existence of nonnegative
 integers $\rho_1$, $\rho_2$, $\ldots$, $\rho_{J}$ such that 
 $\sum_{i=1}^{J} \rho_{i} \leq k$ and such that 
\begin{equation}\label{sumrhologDn}
 \sum_{i=j}^{J} \rho_{i} \log D_n(e^{t_i}) \geq t_j - (J+1) \log(k+1) 
\end{equation}
 for each $j \in \{ 1, 2, \ldots, J \}$, 
 and we proceed to fix a tuple $(\rho_1, \rho_2, \ldots, \rho_J)$
 consisting of integers of the specified form. 
 A combined application of \eqref{Dnexpti} and \eqref{sumrhologDn} then gives us that 
\begin{align}
\begin{split}
 \frac{16}{\log \log n} \sum_{i=j}^{J} \rho_{i} t_{i} (1 + i \log 2)
 & \geq \sum_{i=j}^{J} \rho_{i} \log D_{n}(e^{t_{i}}) \\ 
 & \geq t_{j} - (J+1) \log(k+1).
\end{split}\label{fromlemmas1and2}
\end{align}
 Since $k < (\log \log n)^{2}$, $J \leq \frac{\log \log n}{2 \log 2}$, and $t_{J} \geq \sqrt{\log n}$, we find that 
\begin{align}
 0 & \leq \frac{(J+1) \log(k+1)}{t_{J}} \nonumber \\ 
 & \leq \frac{\left( \frac{\log \log n}{2 \log 2} + 1 \right) \log\left( 1 + \left( \log \log n \right)^2 \right) }{\sqrt{\log n}}. 
 \label{biglog}
\end{align}
 We also may verify that the expression in \eqref{biglog} (and the right-hand side of the last inequality)
 tends to $0$ as $n \to \infty$. 
 Consequently, for all $n$ large enough so that the right-hand side of the last inequality above
 is at most $\frac{1}{2}$, we have that 
\begin{align}
\begin{split}
 (J+1) \log(k+1)
 & \leq \frac{t_{J}}{2} \\ 
 & \leq \frac{t_{j}}{2}
\end{split}\label{reversehalf}
\end{align}
 for each element $j$ in $\{ 1, 2, \ldots, J \}$. 
 From \eqref{reversehalf}, we write 
\begin{equation}\label{halftjlower}
 t_j - (J+1) \log(k+1) \geq \frac{t_j}{2}. 
\end{equation}
 From \eqref{fromlemmas1and2} and \eqref{halftjlower} together, we write 
\begin{equation}\label{sumboundedhalftj}
 \frac{16}{\log \log n} \sum_{i=j}^{J} \rho_{i} t_{i} (1 + i \log 2)
 \geq \frac{t_j}{2}. 
\end{equation}
 By exploiting \eqref{sumboundedhalftj} and the relation $\frac{t_i}{t_j} = 2^{j-i}$, 
 this allows us to deduce that the relation 
\begin{equation}\label{sumgeqloglog}
 \sum_{i=j}^{J} \rho_i(1 + i \log 2) 2^{j-i} 
 \geq \frac{\log \log n}{32} 
\end{equation}
 holds for each element $j$ in $\{ 1, 2, \ldots, J \}$. 
 Dividing both sides of 
 \eqref{sumgeqloglog} by the positive value $1 + j \log 2$
 and summing over $j \in \{ 1, 2, \ldots, J \}$, we find that 
\begin{equation}\label{applyreversesum} 
 \sum_{j=1}^{J} \frac{1}{1 + j \log 2} \sum_{i=j}^{J} \rho_i(1 + i \log 2) 2^{j-i} 
 \geq \frac{\log \log n}{32} \sum_{j=1}^{J} \frac{1}{1 + j \log 2}. 
\end{equation}
 By reversing the order of summation on the left-hand side of \eqref{applyreversesum}, this gives us that 
 $$ \sum_{i=1}^{J} \rho_{i} \sum_{j=1}^{i} \frac{1 + i \log 2}{1 + j \log 2 } 2^{j-i} 
 \geq \frac{\log \log n}{32} \sum_{j = 1}^{J} \frac{1}{1 + j \log 2}. $$
 For integers $i$ and $j$ 
 such that $1 \leq j \leq i \leq J$, we find that 
\begin{align*}
 \frac{1 + i \log 2}{1 + j \log 2}
 & = 1 + \frac{(i - j) \log 2}{1 + j \log 2} \\ 
 & \leq 1 + (i - j) \log 2,
\end{align*}
 making use of the relations among $i - j \geq 0$ and $1 + j \log 2 \geq 1$. 
 As a consequence, for every integer $i$ in $\{ 1, 2, \ldots, J \}$, 
 a reindexing argument applied with $h = i - j$ 
 allows us to obtain the relations such that 
\begin{align*}
 \sum_{j=1}^{i} \frac{1 + i \log 2}{1 + j \log 2} 2^{j-i} 
 & \leq \sum_{h=0}^{i-1} (1 + h \log 2) 2^{-h} \\ 
 & \leq \sum_{h=0}^{\infty} (1 + h \log 2) 2^{-h} \\ 
 & = 2 + 2 \log 2 \\ 
 & < 4.
\end{align*}
 Since each $\rho_{i}$ is nonnegative and $\sum_{i=1}^{J} \rho_{i} \leq k$, 
 we find that 
\begin{align*}
 \frac{\log \log n}{32} \sum_{j=1}^{J} \frac{1}{1 + j \log 2}
 & \leq 4 \sum_{i=1}^{J} \rho_{i} \\ 
 & \leq 4 k.
\end{align*}
 In turn, this produces the relation 
\begin{equation}\label{estimateharmoniclike}
 k \geq \frac{\log \log n}{128} \sum_{j=1}^{J} \frac{1}{1 + j \log 2}. 
\end{equation}
 Since the mapping $x \mapsto \frac{1}{1 + x \log 2}$ is decreasing for real $x \geq 1$, we find that 
\begin{align*}
 \sum_{j=1}^{J} \frac{1}{1 + j \log 2} 
 & \geq \int_{1}^{J + 1} \frac{dx}{1 + x \log 2} \\ 
 & = \frac{1}{\log 2} \log\left( \frac{1 + (J + 1) \log 2}{1 + \log 2} \right). 
\end{align*}
 The definition of $J$ gives us that 
 $J + 1 > \frac{\log \log n}{2 \log 2}$, so that the inequality above then gives us that 
\begin{equation}\label{leadstologloglog}
 \sum_{j=1}^{J} \frac{1}{1 + j \log 2} > \frac{1}{\log 2} \log\left( \frac{1 + \frac{1}{2} \log \log n}{1 + \log 2} \right). 
\end{equation}
 Since $$ \lim_{n \to \infty} \frac{ \log\left( \frac{1 + \frac{1}{2} \log \log n}{1 + \log 2} \right) }{ 
 \log 2 \, \log \log \log n }
 = \frac{1}{\log 2}, $$
 we may deduce from \eqref{leadstologloglog} that 
\begin{equation}\label{deducelogloglog} 
 \sum_{j=1}^{J} \frac{1}{1 + j \log 2} \geq \log \log \log n 
\end{equation}
 for all sufficiently large $n$. 
 Recalling that $k = f(n)$, a combined application of 
 \eqref{estimateharmoniclike} and \eqref{deducelogloglog}
 gives us that 
 $$ f(n) \geq \frac{1}{128} \log \log n \, \log \log \log n. $$
 This and the preceding case whereby $f(n) \geq (\log \log n)^2$
 establish the asserted lower bound for all sufficiently large practical integers $n$. As a consequence, 
 we have that 
 $$ \frac{f(n)}{\log \log n} \geq \frac{1}{128} \log \log \log n $$
 as $n \to \infty$ through the practical integers. 
\end{proof}

\section{Conclusion}
 We briefly conclude by encouraging the exploration of variants and extensions of 
 the number-theoretic function in \eqref{definefn} central to our work. For example, 
 one could also study the analogue of \(f(n)\) obtained by allowing only unitary divisors, with \(n\) restricted to integers for which every \(m\in\{1,\ldots,n\}\) is a sum of distinct unitary divisors of \(n\).
 What can be said in regard to the growth or behavior of the resultant function? 

 \subsection*{AI disclosure}
 The following AI disclosure is based on AI disclosures used and written by the author previously (with numerous parts taken verbatim 
 from previous AI disclosures used and written by the author). 

 Our solution above to Erd\H{o}s's problem is, as indicated above, based on our extensive interactions with GPT-6 Astra Pro, and this is 
 described in more detail below. All AI-generated suggestions were substantially revised, corrected, and independently verified by the 
 author, who assumes full responsibility for the mathematical content. The author's use of AI is fully in accordance with editorial standards 
 on the responsible, ethical, and transparent use of AI. 

 The author inputted a prompt into GPT-6 Astra Pro containing an equivalent version of Erd\H{o}s's problem \cite{Erdos1983,Erdos1998}, 
 (with an explicit attribution to Erd\H{o}s's 1998 contribution), concluding with an explicit request that 
 GPT-6 Astra Pro solve the given problem. After {\tt 10m 55s} of thinking, GPT-6 Astra Pro provided a response beginning with
 the following, and provided an outline of a proof (where $h(n) = f(n)$ in the below excerpt): 
\begin{quote}
``I obtain an affirmative answer, with the stronger uniform lower bound
\begin{equation*}
\boxed{h(n) \geq \frac{1}{128} \log \log n \log \log \log n}
\end{equation*}
 for every sufficiently large practical integer $n$. 

 \ 

\noindent The argument is elementary. Its main step is to impose counting constraints at several denominator sizes {\bf on the same 
 family of representations}. Summing these compatible constraints produces the additional factor 
 $\log \log \log n$.'' 
\end{quote}

 After extensive clarifications, corrections, revisions, suggestions, verifications, calculations, etc., through extensive discussions between 
 the author and GPT-6 Astra Pro, and after extensive and careful reviews of such discussions on the part of the author, this provided a 
 basis for the above solution, written by the author, to Erd\H{o}s's problem. 
 
 Specific illustrations of clarifications, corrections, revisions, etc.\ due to the author include: The use of the binomial sum inequality in 
 \eqref{binomineq} in the proof of Lemma \ref{uniformlemma}, the use of the floor function inequality in \eqref{floorinequality} in the 
 proof of Lemma \ref{uniformlemma}, the derivation of \eqref{reducetoyell2} in the proof of Lemma \ref{uniformlemma}, the derivation 
 of \eqref{splitpossiblev} in the proof of Lemma \ref{uniformlemma}, the clarification in the proof of Lemma \ref{uniformlemma} 
 concerning how the number of possible values for each of $u$ and $v$ (as in \eqref{mainpossiblev} and \eqref{splitpossiblev} and 
 elsewhere) is meant to be understood for $d$ ranging through positive divisors of $n$ such that $d \leq e^{t}$, 
 a justification of the uniformity property required in Lemma \ref{uniformlemma}, the use of \eqref{logygeqhalf} toward the end of 
 the proof of Lemma \ref{uniformlemma}, 
 the thresholds involved in Remark \ref{remthreshold}, 
 the justification of $\sum_{i=1}^{J} r_i(m) \leq k $ involved in the proof of Lemma \ref{lemsumlogD}, 
 the justification within the proof of Lemma \ref{lemsumlogD} 
 that each integer $m \in \{ 1, 2, \ldots, n \}$ 
 belongs to exactly one set of the form $\mathcal{M}_{a_{1}, a_{2}, \ldots, a_{J}}$, 
 the justification within the proof of Lemma \ref{lemsumlogD} 
 on how 
 we are permitted to let $a_i = r_i(m)$
 for each index $i \in \{ 1, 2, \ldots, J \}$, 
 the justification concerning \eqref{mincalM} within the proof of Lemma \ref{lemsumlogD}, 
 clarifications and a correction regarding the use of 
 the generalized pigeonhole principle within the proof of Lemma \ref{lemsumlogD}, 
 a correction of the notation in \eqref{calMsss} that prevented a conflict (arising from a suggestion from GPT-6 Astra Pro) 
 with the notation in \eqref{specialcalM}, 
 a clarification/correction 
 of the possible values for $n$ and for $k$ in the formulation in Lemma \ref{lemsumlogD}, 
 and a justification that sets of the form indicated in \eqref{disjointforell}
 are disjoint for $\ell \in \{ 1, 2, \ldots, R \}$. 
 
 The author has written extensive Mathematica programs for numerically verifying the construction employed above to solve 
 Erd\H{o}s's problem, 
 and these programs are available upon request. 

\bibliographystyle{plain}
\bibliography{seprefe}

\end{document}